\documentclass[12pt]{article}
\usepackage[T1]{fontenc}
\usepackage[utf8]{inputenc}
\usepackage{lmodern}
\usepackage[a4paper,margin=25mm]{geometry}
\usepackage{amsmath,amssymb,amsthm}
\usepackage{microtype}
\usepackage[skip=\baselineskip,indent=1.5em]{parskip}
\usepackage{indentfirst}
\usepackage[hidelinks]{hyperref}
\hypersetup{pdftitle={Uniform Doob-Meyer Decomposition of Optional Semimartingales using Lagrange Multiplier},
 pdfauthor={Mohamed Abdelghani},
 pdfkeywords={uniform Doob-Meyer decomposition, optional stochastic integration, Lagrange duality, equivalent local-martingale measures, non-right-continuous filtrations, right and left jumps},
 pdfsubject={Uniform optional decomposition by Lagrange multipliers; preprint}}
\newtheorem{theorem}{Theorem}
\newtheorem{lemma}{Lemma}
\newcommand{\R}{\mathbb R}
\newcommand{\Q}{\mathcal Q}
\newcommand{\F}{\mathcal F}
\newcommand{\G}{\mathcal G}
\newcommand{\B}{\mathcal B}
\newcommand{\PP}{\mathcal P}
\newcommand{\LL}{\mathcal L}
\newcommand{\CR}{C(\bar{\R}^{d+1})}
\newcommand{\AL}{\mathcal A^+_{\mathrm{loc}}}

\newcommand{\sourceqed}{\hspace{.5em}\ensuremath{\square}}
\newcommand{\sourceproof}{\par\noindent\textit{Proof.}\ }
\numberwithin{equation}{section}
\title{Uniform Doob--Meyer Decomposition of Optional Semimartingales using Lagrange Multiplier\thanks{Working adaptation of H.~F\"ollmer and Yu.~M.~Kabanov, \emph{Optional Decomposition and Lagrange Multipliers} (1998). This optional extension retains the original proof structure. The additional localization and measure-invariance arguments are included in Appendix~\ref{app:details}.}}
\author{Mohamed Abdelghani\\[0.3em]\small Independent researcher\\[0.3em]\small\href{mailto:mnabdelghani@gmail.com}{\texttt{mnabdelghani@gmail.com}}}
\date{}
\begin{document}
\maketitle
\begin{abstract}
We study a uniform Doob--Meyer decomposition for optional
semimartingales on a complete probability space whose filtration
need not satisfy the usual conditions. Let $X$ and $Y$ be optional
semimartingales with regular paths, with $X$ a vector of
driving processes. Assume that $Y$ is a local strong supermartingale under
every equivalent local-martingale measure for $X$. We construct predictable and
optional integrands $f$ and $g$ such that
$Y=Y_0+(f,g)\circ X-C$, where $C$ is optional and
increasing. The construction uses Lagrange multipliers for the
martingale constraints for $X$. It treats both right and left jumps
and yields the same representation under all the equivalent
measures and the original probability. No boundedness assumption
is imposed on the processes, and the integrands need not have
regular paths. An explicit information-release example illustrates
the multipliers and uniformity. In this example, the same
coefficient also minimizes a least-squares loss under every law
in the specified family.
\end{abstract}
\clearpage

\section{Setting and main result}\label{sec:setting}
Let $X$ be an $\R^d$-valued optional semimartingale with regular
paths, and let $Y$ be a real-valued optional semimartingale with
regular paths. The stochastic basis
is $(\Omega,\F,\mathbf F=(\F_t),P)$, where $P$ is the original
probability. We assume that the probability space is complete.
We do not require the filtration to be complete,
right-continuous, or left-continuous. Write $\Q$ for the class of
all probability measures $Q\sim P$ under which $X$ is an optional
local martingale.

We use the notation $X,Y$ and $(f,g)$ of \cite{25}, with $f$
predictable and $g$ optional. Their stochastic integral with
respect to $X$, when it exists, is
\[
 ((f,g)\circ X)_t
 =\int_{(0,t]}f_s\,dX^r_s
  +\int_{[0,t)}g_s\,dX^g_{s+}.
\]
The components $X^r$ and $X^g$ are the right-continuous and
left-continuous parts of a fixed Galchouk decomposition. We prove
at the end that the integral constructed here does not depend on
that choice. Throughout the paper we follow Galchouk's convention:
$\Delta X_t=X_t-X_{t-}$ is the right jump, and
$\Delta^+X_t=X_{t+}-X_t$ is the left jump. By regular paths we mean
paths with finite left and right limits. No path regularity is
required of $f$ or $g$.

All supermartingale assertions are understood in the strong sense,
using stopping times. We use Galchouk's notions of optional local
martingales, localization, and stochastic integration
\cite{15,16}. Our main reference for the foundations of optional
processes is Abdelghani and Melnikov's \emph{Optional Processes:
Theory and Applications} \cite{17}, including stopping times,
optional martingales, and stochastic integration on unusual
stochastic bases. We recall only the results needed in the proof.
For section and projection theorems without the usual conditions
we use Dellacherie--Meyer \cite{18} and \cite{21}, Appendix~I.
Auxiliary measures may be completed for measurable selection,
but the filtration itself is left unchanged.

\begin{theorem}\label{thm:1}
Suppose $\Q\ne\varnothing$. Let $Y$ be an optional semimartingale
with regular paths, and assume that $Y$ is an optional local
supermartingale under every $Q\in\Q$. There are a predictable
integrand $f$, an optional integrand $g$, and an increasing
optional process $C$ with $C_0=0$ for which
$Y=Y_0+(f,g)\circ X-C$.
\end{theorem}

The proof proceeds as follows. The supermartingale assumptions
yield local inequalities for the drifts and the two jump laws.
Lagrange multipliers turn these inequalities into integrands
$f,g$. We then show that their residual
$C=Y_0+(f,g)\circ X-Y$ is optional and increasing. Finally,
invariance of the stochastic integral under equivalent changes
of probability gives one representation under all the laws in
$\Q$ and the original $P$.

The theorem asks for a single pair of integrands that makes
$Y-(f,g)\circ X$ decreasing. This is the meaning of
uniformity: the same representation works for every $Q\in\Q$
and for the original probability $P$. The process $C$ is optional;
it need not be predictable or uniquely determined.

We use the Lagrange-multiplier method of F\"ollmer and Kabanov
\cite{23}, retaining its finite-dimensional separation argument
and the structure of its continuous-time proof. The contribution
here is a direct construction on the original filtration for
optional semimartingales with both right and left jumps. The
additional steps treat the two conditional jump laws, construct
predictable and optional multipliers, and verify that the resulting
stochastic integral is common to the equivalent laws. The
martingale constraints for $X$ and the supermartingale inequalities
for $Y$ give the integrands $f,g$ and the residual inequalities
that make $C$ optional and increasing.

Abdelghani and Melnikov \cite{25} developed a projection approach
to optional decomposition on unusual stochastic bases. In that
approach, the remainder is obtained by optional projection from
the right-continuous filtration. Under the relevant integrability
conditions, projecting an increasing process gives an optional
submartingale; additional conditions are needed to ensure that
the projected remainder itself is increasing. Here the increase
of $C$ follows directly from the multiplier inequalities on the
original filtration. The formulation also allows $Y$ to take
both positive and negative values, with no local boundedness
assumption on $X$.

Kramkov \cite{12} proved an optional decomposition theorem
under local boundedness of $X$ and nonnegativity of $Y$.
The formulation here imposes neither restriction. We illustrate
the representation through explicit information releases and
then examine a regression coefficient common to a family of
sampling laws.

Section~\ref{sec:lagrangian} formulates the local optimization
problem and constructs measurable minimizing multipliers.
Section~\ref{sec:remainder} turns them into stochastic integrands
and an increasing remainder. Section~\ref{sec:uniformity}
establishes uniformity and completes the proof of
Theorem~\ref{thm:1}. Section~\ref{sec:applications} gives the
examples and regression criterion. The detailed localization
and change-of-probability arguments are in
Appendix~\ref{app:details}.

\section{The Lagrangian and its multipliers}\label{sec:lagrangian}
We first express the drift constraints under a change of
probability. This gives the local optimization problem, followed
by the lemmas that produce measurable minimizing multipliers.
Together with Sections~\ref{sec:remainder}--\ref{sec:uniformity},
this section proves Theorem~\ref{thm:1}.

\subsection{Local decomposition and changes of probability}\label{sec:local-data}
Fix $Q_0\in\Q$ as the reference martingale probability.
The symbol $P$ continues to denote the original probability.
In this section and Section~\ref{sec:remainder}, expectations,
conditional laws, and characteristics are taken under $Q_0$
unless another law is specified; in particular, $E$ means
$E_{Q_0}$. Section~\ref{sec:uniformity} establishes the same
representation under every $Q\in\Q$ and under $P$.
Set $W=(X,Y)$.
For $x\in\R^{d+1}$, write $\pi(x)=(x^1,\ldots,x^d)$ for
its first $d$ coordinates. We first write the local special
optional semimartingale decomposition of $W$.

The localization argument in Appendix~\ref{app:localization} gives
$Y=Y_0+M-U$ locally, with $M$ an optional local martingale and
$U$ strongly predictable, increasing and locally integrable.
It applies Galchouk's class-$(D)$ decomposition
\cite{15}, Theorem~3.6, after ordinary or broad stopping at
an exit level, and checks the boundary right limits before
joining the pieces. Thus no global class-$(DL)$ hypothesis
is needed. Here and below, strongly predictable means that
$U$ is predictable and $U_+$ is optional.

Let $\mu$ and $\eta$ record the right and left jumps of $W$.
Their compensators are the predictable measure $\nu$ and the
optional measure $\lambda$, respectively. The local canonical
decomposition is
\begin{equation}\label{eq:3.1}
 W=W_0+W^c+x*(\mu-\nu)+x\star(\eta-\lambda)+D
\end{equation}
Here $W^c=(X^c,Y^c)$ is a continuous local martingale, $\Sigma$ is
its covariance process, and $D$ is strongly predictable with
locally integrable variation; see \cite{15}, Theorem~4.1, and
\cite{16}, Section~4.
The integration intervals are $(0,t]$ for $*$ and $[0,t)$ for
$\star$.

Under $Q_0$, $X$ is a local martingale and $Y$ is a
local supermartingale. Thus the first
$d$ coordinates of $D$ are zero, while its last coordinate is
$-U$, where $U$ is strongly predictable and increasing, with
$U_0=0$. Separating the coordinates of $X$ and $Y$ gives
\begin{equation}\label{eq:3.2}
 X=X_0+X^c+\pi(x)*(\mu-\nu)+\pi(x)\star(\eta-\lambda),
\end{equation}
\begin{equation}\label{eq:3.3}
 Y=Y_0+Y^c+x^{d+1}*(\mu-\nu)+x^{d+1}\star(\eta-\lambda)-U,
\end{equation}
The projection $\pi$ retains the coordinates of $X$. The same
decomposition gives the atom identities
\begin{equation}\label{eq:3.4}
 \begin{aligned}
 \int\pi(x)\nu(\{t\},dx)&=0,&
 \int x^{d+1}\nu(\{t\},dx)&=-\Delta U_t,\\
 \int\pi(x)\lambda(\{t\},dx)&=0,&
 \int x^{d+1}\lambda(\{t\},dx)&=-\Delta^+U_t.
 \end{aligned}
\end{equation}
and the local integrability of
$(|x|^2\wedge|x|)*\nu+(|x|^2\wedge|x|)\star\lambda$.
For the compensators and their conditional laws at atoms we use
\cite{16}, Lemmas~3.1 and~3.3. We write $\AL$ for the class
of locally integrable increasing processes.

For the truncation $h(x)=xI_{|x|\le1}$, the optional
characteristics are $(B,\Sigma,\nu,\lambda)$, with
$B=D-xI_{|x|>1}*\nu-xI_{|x|>1}\star\lambda$.
We now put the characteristic drifts on a common clock. Denote
the time-atom part of $\lambda$ by $\lambda^a$ and set
$\lambda^c=\lambda-\lambda^a$. Remove the left jumps of $U$
by setting $U^r_t=U_t-\sum_{s<t}\Delta^+U_s$. For
$w(x)=|x|^2\wedge|x|$, take
\[
 A=U^r+\operatorname{tr}\Sigma+w*\nu+w\star\lambda^c.
\]
The last term is continuous and adapted, hence predictable.
More generally, the atomless part of an optional measure that
avoids stopping-time graphs is predictable; this is
\cite{21}, Appendix~I, no.~12. The disintegrations in
\cite{16}, Lemmas~3.1 and~3.3, allow versions with
$U^r=u\cdot A$, $\Sigma^{ij}=c^{ij}\cdot A$,
$\nu(\omega,dt,dx)=K(\omega,t,dx)dA_t(\omega)$, and
\[
 \lambda(\omega,dt,dx)=K^g(\omega,t,dx)dA_t(\omega)
                         +\lambda^a(\omega,dt,dx).
\]
The kernel $K^g$ is zero at jumps of $A$ and has a predictable
version on its continuous part. Write $\PP$ for the predictable
sigma-field on $\Omega\times\R_+$. We choose $u$ predictable
and $c$ predictable with values in the nonnegative symmetric
$(d+1)\times(d+1)$ matrices. Both $K(\omega,t,dx)$ and
$K^g(\omega,t,dx)$ are kernels from $(\Omega\times\R_+,\PP)$
to $(\R^{d+1},\B^{d+1})$, with the properties stated in
\cite{8}, II.2.11; compare the right-continuous construction in
\cite{8}, II.2.9.

We next describe the changes of probability used in the
optimization. Their parameters are a predictable
$\R^{d+1}$-valued process $\beta$, a positive predictable
function $\rho=\rho(\omega,t,x)$, and a positive optional function
$\rho^g=\rho^g(\omega,t,x)$. The perturbations used below satisfy
\[
 \begin{aligned}
 H_\infty&:=\beta'c\beta\cdot A_\infty
                      +(1-\sqrt \rho)^2*\nu_\infty
                      +(1-\sqrt{\rho^g})^2\star\lambda_\infty\\
 &\qquad+\sum_{s\ge0}
        \bigl(\sqrt{1-a_s}-\sqrt{1-\widehat \rho_s}\bigr)^2\\
 &\qquad+\sum_{s\ge0}
        \bigl(\sqrt{1-a^g_s}-\sqrt{1-\widehat \rho^g_s}\bigr)^2<\infty,
 \end{aligned}
\]
together with $\{0<a<1\}=\{0<\widehat \rho<1\}$ and
$\{a=1\}=\{\widehat \rho=1\}$, where
\[
 \begin{aligned}
 a_s&:=\nu(\{s\},\R^{d+1}),&
 \widehat \rho_s&:=\int \rho(s,x)\nu(\{s\},dx),\\
 a^g_s&:=\lambda(\{s\},\R^{d+1}),&
 \widehat \rho^g_s&:=\int \rho^g(s,x)\lambda(\{s\},dx).
 \end{aligned}
\]
We impose the analogous relations on $a^g$ and $\widehat \rho^g$.
These restrictions include the likelihood of no jump at an atom.

Lemma~\ref{lem:local-inequalities} will construct the equivalent laws needed for the proof.
Once a law $\widetilde Q$ realizes the parameters, Gasparyan's
optional Girsanov formulas \cite{19}, Theorems~3.3--3.4, give
its characteristics $(\widetilde B,\widetilde \Sigma,\widetilde\nu,
\widetilde\lambda)$ as follows; the right-continuous counterparts
are \cite{8}, III.3.24 and III.5.7:
\begin{equation}\label{eq:3.5}
 \widetilde B=B+c\beta\cdot A+xI_{\{|x|\le1\}}(\rho-1)*\nu
                   +xI_{\{|x|\le1\}}(\rho^g-1)\star\lambda,
\end{equation}
\[
 \widetilde \Sigma=\Sigma,\qquad\widetilde\nu=\rho\nu,\qquad
 \widetilde\lambda=\rho^g\lambda.
\]
The integrals in \eqref{eq:3.5} are well defined. Under
$\widetilde Q$, the special optional decomposition of $W$ is
\[
 W=W_0+\widetilde W^c+x*(\mu-\rho\nu)
                       +x\star(\eta-\rho^g\lambda)+\widetilde D,
\]
with $(|x|^2\wedge|x|)\rho*\nu_t+
(|x|^2\wedge|x|)\rho^g\star\lambda_t<\infty$ for finite $t$ and
$\widetilde B=\widetilde D-xI_{|x|>1}\rho*\nu
-xI_{|x|>1}\rho^g\star\lambda$.

Membership in $\Q$ requires the drift of $X$ to vanish. In
terms of the first $d$ coordinates of $\widetilde D$, this means
\begin{equation}\label{eq:3.6}
 \sum_{j=1}^{d+1}c^{ij}\beta^j\cdot A+x^i(\rho-1)*\nu
       +x^i(\rho^g-1)\star\lambda=0,\qquad i\le d.
\end{equation}
The hypothesis on $Y$ requires its drift under the same law
to be decreasing:
\begin{equation}\label{eq:3.7}
 \begin{gathered}
 \sum_{j=1}^{d+1}c^{d+1,j}\beta^j\cdot A+x^{d+1}(\rho-1)*\nu
       +x^{d+1}(\rho^g-1)\star\lambda-U\\
              \text{is a decreasing process.}
 \end{gathered}
\end{equation}
All these drift terms are finite on finite horizons, since
\begin{equation}\label{eq:3.8}|c\beta|\cdot A_t<\infty,\end{equation}
\begin{equation}\label{eq:3.9}
 |x(\rho-1)|*\nu_t+|x(\rho^g-1)|\star\lambda_t<\infty.
\end{equation}
Away from the left-jump atoms, write the two drift requirements
with respect to the common clock:
\begin{equation}\label{eq:3.10}
 \begin{aligned}
 \sum_{j=1}^{d+1}c_t^{ij}(\omega)\beta_t^j
 &+\int x^i(\rho(\omega,t,x)-1)K(\omega,t,dx)\\
 &+\int x^i(\rho^g(\omega,t,x)-1)K^g(\omega,t,dx)=0,\qquad i\le d,
 \end{aligned}
\end{equation}
\begin{equation}\label{eq:3.11}
 \begin{aligned}
 \sum_{j=1}^{d+1}c_t^{d+1,j}(\omega)\beta_t^j
 &+\int x^{d+1}(\rho(\omega,t,x)-1)K(\omega,t,dx)\\
 &+\int x^{d+1}(\rho^g(\omega,t,x)-1)K^g(\omega,t,dx)\le u_t.
 \end{aligned}
\end{equation}
The relations hold $Q_0\otimes A$-a.e. At a left-jump atom,
they become
\[
 \int\pi(x)\rho^g(t,x)\lambda(\{t\},dx)=0,\qquad
 \int x^{d+1}\rho^g(t,x)\lambda(\{t\},dx)\le0.
\]
The conditioning there is on $\F_t$. At a right-jump atom the
corresponding conditional law uses $\F_{t-}$.

Write $\CR$ for the continuous real-valued functions on the
one-point compactification of $\R^{d+1}$. Positivity of a
likelihood refers to finite points; its value at infinity may
be zero. For $(\omega,t)\in\{a=0\}$, let $\LL_{\omega,t}$ consist
of triples $(\beta,\rho,\rho^g)\in\R^{d+1}\times
C_+(\bar\R^{d+1})^2$ satisfying the integrability conditions
\begin{equation}\label{eq:3.12}
 \begin{aligned}
 \int(|x|^2\wedge|x|)\rho(x)K(\omega,t,dx)
 +\int(|x|^2\wedge|x|)\rho^g(x)K^g(\omega,t,dx)&<\infty,\\
 \int\bigl(\sqrt{\rho(x)}-1\bigr)^2K(\omega,t,dx)
 +\int\bigl(\sqrt{\rho^g(x)}-1\bigr)^2K^g(\omega,t,dx)&<\infty,
 \end{aligned}
\end{equation}
and the martingale constraint
\begin{equation}\label{eq:3.13}
 \begin{aligned}
 \sum_{j=1}^{d+1}c_t^{ij}(\omega)\beta^j
       &+\int x^i(\rho(x)-1)K(\omega,t,dx)\\
       &+\int x^i(\rho^g(x)-1)K^g(\omega,t,dx)=0,\qquad i\le d;
 \end{aligned}
\end{equation}
If $0<a_t<1$, retain also the no-jump normalization
\begin{equation}\label{eq:3.14}
 0<\int \rho(x)\nu(\omega,\{t\},dx)<1
\end{equation}
If $a_t=1$, use instead
\begin{equation}\label{eq:3.15}
 \int \rho(x)\nu(\omega,\{t\},dx)=1.
\end{equation}

\subsection{The constrained problem and the Lagrangian}\label{sec:optimization}
Fix $(\omega,t)$ for the common-clock problem. Let $G$ be the
domain obtained from $\LL_{\omega,t}$ by removing the
martingale equality \eqref{eq:3.13}, while retaining positivity,
the integrability conditions \eqref{eq:3.12}, and the atom
normalization \eqref{eq:3.14} or \eqref{eq:3.15} where applicable.
Write $z=(\beta,\rho,\rho^g)$. The objective $J(z)$ is the
drift of $Y$ on the left of \eqref{eq:3.11}, and $l(z)$ is
the vector of drifts of $X$ on the left of \eqref{eq:3.10}.
The local optimization problem is
\begin{equation}\label{eq:3.18}\text{maximize }J(z)\end{equation}
subject to
\begin{equation}\label{eq:3.19}l(z)=0,\end{equation}
\begin{equation}\label{eq:3.20}z\in G.\end{equation}
Thus we maximize the local drift of $Y$ over changes that keep
the local drift of $X$ equal to zero. The Lagrangian is
$J(z)+\lambda l(z)$, with $\lambda\in\R^d$ a multiplier for
this equality. If $J^*$ denotes the constrained value, the
identity to be established is
\begin{equation}\label{eq:local-duality}
 \inf_{\lambda\in\R^d}\sup_{z\in G}\{J(z)+\lambda l(z)\}
       =\sup_{\substack{z\in G\\l(z)=0}}J(z)=J^*.
\end{equation}
Lemma~\ref{lem:local-inequalities} will show that $J^*\le u_t$, using the supermartingale
assumption under all laws in $\Q$. Lemma~\ref{lem:attainment} will prove the
identity, attainment, and measurable selection. The predictable
minimizing multiplier supplies $f$. At left-jump atoms the
same argument uses the full conditional law given $\F_t$;
the resulting optional multiplier supplies $g$.

\subsection{Multiplier lemmas}\label{sec:multiplier-lemmas}
The following three lemmas supply the separation and selection
steps for the optimization problem above. Lemma~\ref{lem:duality} establishes
duality and attainment for a probability law, Lemma~\ref{lem:conditional} gives a
measurable conditional multiplier, and Lemma~\ref{lem:likelihoods} permits continuous
likelihoods without changing the required moments. They are the
finite-dimensional tools of F\"ollmer--Kabanov \cite{23}.
Write $m(h)=\int h\,dm$. The space $\CR$ is Polish, as required
for the selection argument.

\begin{lemma}[Duality and multiplier attainment]\label{lem:duality}
Fix a probability measure $m$ on $\R^{d+1}$, and set
$G=\{\rho\in\CR:\rho>0,\ m(\rho)=1,\ m(|x|\rho)<\infty\}$.
Suppose $G_0:=G\cap\{\rho:m(\pi \rho)=0\}$ is nonempty and
$m(x^{d+1}\rho)\le0$ for every $\rho\in G_0$. Then the following
statements hold.
\par (a) The primal and dual values agree:
\begin{equation}\label{eq:2.1}
 \inf_{\lambda\in\R^d}\sup_{\rho\in G}
   (m(x^{d+1}\rho)+\lambda m(\pi \rho))
       =\sup_{\rho\in G_0}m(x^{d+1}\rho);
\end{equation}
\par (b) The infimum is attained: the set $\LL$ of
$\lambda^*\in\R^d$ satisfying
\begin{equation}\label{eq:2.2}
 \sup_{\rho\in G}(m(x^{d+1}\rho)+\lambda^*m(\pi \rho))
     =\inf_\lambda\sup_{\rho\in G}(m(x^{d+1}\rho)+\lambda m(\pi \rho))
\end{equation}
is nonempty.
\par (c) Every $\lambda^*\in\LL$ satisfies
$x^{d+1}+\lambda^*\pi(x)\le0$ $m$-a.s.
\end{lemma}

\sourceproof The constrained problem is
\begin{equation}\label{eq:2.3}
 \text{maximize }J(\rho):=m(x^{d+1}\rho)
\end{equation}
subject to
\begin{equation}\label{eq:2.4}m(\pi \rho)=0,\end{equation}
\begin{equation}\label{eq:2.5}\rho\in G.\end{equation}
Its value $J^*$ is nonpositive by assumption. We will remove the
equality constraint by finding $\lambda^*\in\R^d$ such that
\begin{equation}\label{eq:2.6}
 \sup_{\rho\in G}(m(x^{d+1}\rho)+\lambda^*m(\pi \rho))=J^*.
\end{equation}

First discard any linear dependencies among the components of
$\pi(x)$ in $L^0(m)$. It is therefore enough to treat the case
where those components are linearly independent. Choose a feasible
$\rho^0\in G_0$. For every $\lambda\in\R^d$,
$m(\lambda\pi \rho^0)=0$. Since $\rho^0$ is strictly positive,
$\lambda\pi\le0$ $m$-a.s. would force $\lambda\pi=0$
$m$-a.s., and linear independence would then give $\lambda=0$.

Consider the nonempty convex set
\[
 \Xi:=\{(y_1,y_2)\in\R^1\times\R^d:
      y_1<m(x^{d+1}\rho),\ y_2=m(\pi \rho)\text{ for some }\rho\in G\}.
\]
The definition of $J^*$ excludes $(J^*,0)$ from $\Xi$.
Separation gives a nonzero
$\Lambda=(\lambda_1,\lambda_2)\in\R^{d+1}$ with
\begin{equation}\label{eq:2.7}
 \lambda_1y_1+\lambda_2y_2\le\lambda_1J^*
\end{equation}
throughout the closure of $\Xi$. Because its first coordinate
can decrease without bound, $\lambda_1\ge0$. If
$\lambda_1=0$, separation would imply the following inequality
for every $\rho\in G$, and hence for every nonnegative Borel $\rho$
with $m(\rho)<\infty$ and $m(|x|\rho)<\infty$:
\[
 m(\lambda_2\pi \rho)=\lambda_2m(\pi \rho)\le0.
\]
The extension to nonnegative tests follows by mixing the feasible
$\rho^0$ with continuous nonnegative functions of compact support,
normalizing, and then approximating Borel tests on bounded sets.
It follows that $\lambda_2\pi\le0$ $m$-a.s. The observation
above then gives $\lambda_2=0$, contradicting $\Lambda\ne0$.
Thus $\lambda_1>0$.

We may now set $\lambda^*=\lambda_2/\lambda_1$. Dividing
\eqref{eq:2.7} by $\lambda_1$ yields
\[
 \sup_{\rho\in G}(m(x^{d+1}\rho)+\lambda^*m(\pi \rho))\le J^*.
\]
The opposite bound holds for every multiplier:
\begin{equation}\label{eq:2.8}
 \sup_{\rho\in G}(m(x^{d+1}\rho)+\lambda m(\pi \rho))
 \ge\sup_{\substack{\rho\in G,\ m(\pi \rho)=0}}
        (m(x^{d+1}\rho)+\lambda m(\pi \rho))=J^*
\end{equation}
Together these bounds prove \eqref{eq:2.6}, the duality identity
\eqref{eq:2.1}, and attainment. This establishes (a) and (b).
For any $\lambda^*\in\LL$, \eqref{eq:2.6} also gives
$m((x^{d+1}+\lambda^*\pi)\rho)\le0$ for every nonnegative Borel
$\rho$ with $m(\rho)<\infty$ and $m(|x|\rho)<\infty$. Testing on the
set where the integrand is positive proves (c).\sourceqed

\par\noindent\textit{Application to optional processes.}
The lemma depends only on a probability law and a linear
constraint. The two jump directions enter when we use its
conditional form. For a predictable right-jump atom, Lemma~\ref{lem:conditional} is
applied to $(\Delta X_t,\Delta Y_t)$ given $\F_{t-}$; its
multiplier supplies $f$. For an optional left-jump atom,
we condition $(\Delta^+X_t,\Delta^+Y_t)$ on $\F_t$ and obtain
$g$. Lemmas~\ref{lem:local-inequalities}--\ref{lem:attainment} verify the conditional inequalities and make
the selections measurable. The continuous parts of the two
compensators are handled together in their optimization problem.

\begin{lemma}[Measurable conditional multipliers]\label{lem:conditional}
Let $\G\subseteq\F$ be a sigma-field, and let $\xi$ and $\eta$
be random variables with values in $\R$ and $\R^d$.
Suppose there is at least one $z>0$ with $E(z\mid\G)=1$,
$E(|\eta z|\mid\G)<\infty$, $E(|\xi z|\mid\G)<\infty$,
and $E(\eta z\mid\G)=0$. If $E(\xi z\mid\G)\le0$ for
every such $z$, there is a $\G$-measurable
$\lambda^*\in\R^d$ for which $\xi+\lambda^*\eta\le0$
$Q_0$-a.s.
\end{lemma}

\sourceproof For the selection argument we may complete
$(\Omega,\F,Q_0)$ and $\G$, and restrict $z$ to be
$\sigma\{\G,\xi,\eta\}$-measurable. We return to the original
$\G$ at the end. Let $m(\omega,dx)$ be the conditional law of
$(\eta,\xi)$ given $\G$. The assumption says that every
strictly positive $\G\otimes\B^{d+1}$-measurable function $\rho$
on $\Omega\times\R^{d+1}$ satisfying
\begin{equation}\label{eq:2.9}
 \int \rho(\omega,x)m(\omega,dx)=1,
\end{equation}
\begin{equation}\label{eq:2.10}
 \int |x|\rho(\omega,x)m(\omega,dx)<\infty\qquad Q_0\text{-a.s.},
\end{equation}
\begin{equation}\label{eq:2.11}
 \int\pi(x)\rho(\omega,x)m(\omega,dx)=0\qquad Q_0\text{-a.s.}
\end{equation}
also satisfies
\begin{equation}\label{eq:2.12}
 \int x^{d+1}\rho(\omega,x)m(\omega,dx)\le0\qquad Q_0\text{-a.s.},
\end{equation}
A strictly positive feasible function $\rho^0$ exists by hypothesis.

Our objective is a $\G$-measurable $\lambda^*$ with
$x^{d+1}+\lambda^*\pi(x)\le0$ $m(\omega,dx)$-a.s. for almost
every $\omega$. We first pass from the conditional assertion to
an assertion for each conditional law outside a single null set.
Specifically, we seek $\Gamma\in\G$ with $Q_0(\Gamma)=1$ such
that, for $\omega\in\Gamma$, every $\rho\in\CR$ with $\rho>0$ and
\begin{equation}\label{eq:2.13}
 m(\omega,\rho):=\int \rho(x)m(\omega,dx)=1,
\end{equation}
\begin{equation}\label{eq:2.14}
 m(\omega,|x|\rho):=\int|x|\rho(x)m(\omega,dx)<\infty,
\end{equation}
\begin{equation}\label{eq:2.15}
 m(\omega,\pi \rho):=\int\pi(x)\rho(x)m(\omega,dx)=0
\end{equation}
satisfies
\begin{equation}\label{eq:2.16}
 m(\omega,x^{d+1}\rho):=\int x^{d+1}\rho(x)m(\omega,dx)\le0.
\end{equation}
The possible violations form the set
\[
 B:=\{(\omega,\rho)\in\Omega\times\CR:
      \rho>0,\ \text{\eqref{eq:2.13}--\eqref{eq:2.15} hold but \eqref{eq:2.16} does not}\}
\]
which belongs to $\G\otimes\B(\CR)$. Define $\Gamma$ as the
complement of its projection onto $\Omega$. On $\Gamma^c$,
the selection theorem \cite{3}, III.44--45, gives a measurable
$F:\Omega\to\CR$ with $(\omega,F(\omega))\in B$.
Completeness of $(\Omega,\G,Q_0)$ is used here. The evaluation
$F(\omega,x)=F(\omega)(x)$ is
$\G\otimes\B^{d+1}$-measurable, since it is measurable in
$\omega$ and continuous in $x$. Use $F(\omega,x)$ on
$\Gamma^c$ and $\rho^0(\omega,x)$ on $\Gamma$ to define
$\widetilde \rho$. If $Q_0(\Gamma^c)>0$, this likelihood would
satisfy \eqref{eq:2.9}--\eqref{eq:2.11} and violate
\eqref{eq:2.12}. Hence $Q_0(\Gamma)=1$.

Outside a null set $N\in\G$, the feasible function
$\rho^0(\omega,\cdot)$ has the properties
\eqref{eq:2.13}--\eqref{eq:2.16}. Lemma~\ref{lem:likelihoods} replaces it by
$\rho_1^0(\omega,\cdot)\in\CR$ with the same moments.
Lemma~\ref{lem:duality} therefore applies to $m(\omega,\cdot)$ for
$\omega\notin N\cup\Gamma^c$. At each such point it supplies
a nonempty multiplier set $\LL(\omega)$. It remains to select
one multiplier measurably.

For this purpose, the map
\[
 \Phi:(\omega,\rho,\lambda)\mapsto
       m(\omega,x^{d+1}\rho)+\lambda m(\omega,\pi \rho)
\]
is $\G\otimes\B(\CR)\otimes\B^d$-measurable. The sets
\[
 \Delta_N:=\{(\omega,\rho)\in\Omega\times\CR:\rho>0,
                    \ m(\omega,\rho)=1,\ m(\omega,|x|\rho)\le N\}
\]
and
\[
 \Delta:=\{(\omega,\rho)\in\Omega\times\CR:\rho>0,
                    \ m(\omega,\rho)=1,\ m(\omega,|x|\rho)<\infty\}
\]
are also measurable; see \cite{2}, Lemma~2.5. Let $G_N(\omega)$
and $G(\omega)$ be their sections. Define
$\widetilde\Phi_N(\omega,\rho,\lambda)=\Phi(\omega,\rho,\lambda)$
on $\Delta_N$ and $-\infty$ elsewhere. For fixed $\lambda$
this is $\G\otimes\B(\CR)$-measurable. Consequently,
\[
 \phi_N(\omega,\lambda):=\sup_{\rho\in G_N(\omega)}\Phi(\omega,\rho,\lambda)
       =\sup_{\rho\in\CR}\widetilde\Phi_N(\omega,\rho,\lambda)
\]
is measurable in $\omega$ by \cite{3}, IV.33. If
$G_N(\omega)$ is empty, this function is identically $-\infty$.
Otherwise it is a finite, locally bounded convex function of
$\lambda$, and so is continuous. These two properties give joint
$\G\otimes\B^d$-measurability. Taking the supremum over $N$
gives the same measurability for
$\phi(\omega,\lambda)=\sup_{\rho\in G(\omega)}\Phi(\omega,\rho,\lambda)$.
The constrained value
\[
 J^*(\omega)=\sup\{m(\omega,x^{d+1}\rho):\rho\in G(\omega),\ 
                                      m(\omega,\pi\rho)=0\}
\]
is measurable for the completed base sigma-field by the same
projection theorem: for every real $a$, the set $\{J^*>a\}$
is the projection of the measurable set of feasible likelihoods
whose objective exceeds $a$. It is finite outside the null set
already removed. By Lemma~\ref{lem:duality},
\[
 \{(\omega,\lambda):\lambda\in\LL(\omega)\}
       =\{(\omega,\lambda):\phi(\omega,\lambda)=J^*(\omega)\}
\]
is therefore measurable with nonempty closed sections there.
Another application of the selection theorem gives an actual
minimizing multiplier $\lambda^*(\omega)$.
A finite real-valued vector measurable for the completion of
$\G$ has a version measurable for the original $\G$. Choosing
that version proves the assertion without changing its
almost-sure meaning.\sourceqed

\begin{lemma}[Continuous likelihoods with prescribed moments]\label{lem:likelihoods}
Suppose $m$ is a probability measure on $(\R^n,\B^n)$ and
$\rho>0$ is Borel measurable, with $m(\rho)=1$ and $m(|x|\rho)<\infty$.
There is a continuous $\rho_1\in C(\bar\R^n)$ with $\rho_1>0$,
$m(\rho_1)=1$, and $m(|x|\rho_1)<\infty$, such that
$m(x\rho_1)=m(x\rho)$.
\end{lemma}

\sourceproof Center the prescribed moment at $a=m(x\rho)$.
With $m_a(B)=m(B+a)$ and $\rho^a(x)=\rho(x+a)$,
we have $m_a(x\rho^a)=0$. We therefore need only prove the
zero-moment case. In that case $\widetilde m(dx)=\rho(x)m(dx)$
is an equivalent martingale measure for the identity map.
Theorem~2.1 of \cite{2} supplies one with continuous positive
density $\rho_1\in C(\bar\R^n)$. Translating back gives the
required moment.\sourceqed

\subsection{Inequalities from equivalent martingale laws}\label{sec:local-inequalities}
We now connect the hypothesis on $Y$ to the local optimization
problem. The following lemma makes the drift inequality hold
simultaneously for all admissible local likelihoods outside a
single null set. This is what allows one subsequent selection
of the integrands.

\begin{lemma}[Simultaneous local drift inequalities]\label{lem:local-inequalities}
There is a predictable set $\Gamma$ with
$(Q_0\otimes A)(\bar\Gamma)=0$ such that, at each
$(\omega,t)\in\Gamma$,
\begin{equation}\label{eq:3.16}
 \begin{aligned}
 \sum_{j=1}^{d+1}c_t^{d+1,j}(\omega)\beta^j
       &+\int x^{d+1}(\rho(x)-1)K(\omega,t,dx)\\
       &+\int x^{d+1}(\rho^g(x)-1)K^g(\omega,t,dx)\le u_t(\omega)
 \end{aligned}
\end{equation}
for every $(\beta,\rho,\rho^g)\in\LL_{\omega,t}$. At left-jump
atoms, the conditional inequality for $Y$ likewise holds for every
positive normalized conditional likelihood that satisfies the
martingale constraint.
\end{lemma}

\sourceproof We prove the assertion by turning any selected
violation into an equivalent martingale law. This combines the
selection argument of F\"ollmer--Kabanov \cite{23} with the
optional density results in \cite{19,20}. In the parameter space
$\Omega\times\R_+\times\R^{d+1}\times\CR^2$, consider
\[
 \begin{aligned}
 &\Delta:=\Bigl\{(\omega,t,\beta,\rho,\rho^g):\ |\beta|\le k_1,\\
 &\int(|x|^2\wedge|x|)\rho(x)K(\omega,t,dx)
   +\int\bigl(\sqrt{\rho(x)}-1\bigr)^2K(\omega,t,dx)\\
 &\quad+\int(|x|^2\wedge|x|)\rho^g(x)K^g(\omega,t,dx)
   +\int\bigl(\sqrt{\rho^g(x)}-1\bigr)^2K^g(\omega,t,dx)\le k_2,\\
 &\rho(x)>0,\ \rho^g(x)>0,\ \text{\eqref{eq:3.10} holds, \eqref{eq:3.11} fails}\Bigr\}
                                      \cap\Delta_1\cap\Delta_2
 \end{aligned}
\]
where the atom restrictions are
\[
\Delta_1:=
\begin{cases}
 \Omega\times\R_+\times\R^{d+1}\times\CR^2,
          &(\omega,t)\notin\{0<a<1\},\\
 \Omega\times\R_+\times\R^{d+1}\times
       \bigl\{(\rho,\rho^g):0<\widehat \rho_t<1\bigr\},
          &(\omega,t)\in\{0<a<1\},
\end{cases}
\]
\[
\Delta_2:=
\begin{cases}
 \Omega\times\R_+\times\R^{d+1}\times\CR^2,
          &(\omega,t)\notin\{a=1\},\\
 \Omega\times\R_+\times\R^{d+1}\times
       \bigl\{(\rho,\rho^g):\widehat \rho_t=1\bigr\},
          &(\omega,t)\in\{a=1\}.
\end{cases}
\]
This set is measurable for
$\bar\PP\otimes\B^{d+1}\otimes\B(\CR^2)$, with $\bar\PP$
the completion of $\PP$ under $Q_0\otimes A$.

If the assertion fails, some $k_1,k_2$ give a projection of
$\Delta$ with positive $Q_0\otimes A$-measure. Restrict further to
\[
 \|\rho\|_\infty+\|\rho^g\|_\infty\le k_3,\qquad
 a=1\ \text{or}\ 1-a\ge k_3^{-1},\qquad t\le n,\quad A_t\le n.
\]
As $k_3,n$ increase, these sets exhaust the parameter domain.
One of them therefore still contains violations on a base set
of positive measure. Select $\beta,\rho,\rho^g$ there as in Lemma~\ref{lem:conditional},
and choose versions on the original predictable sigma-field.
Use $(\beta,\rho,\rho^g)=(0,1,1)$ elsewhere and set $\rho^g=1$ on
the left-atom graphs. These choices preserve the martingale constraint.

At right-jump atoms we must specify the likelihood of no jump.
Set
\[
 q_t=\frac{1-\widehat \rho_t}{1-a_t}\quad\text{if }0<a_t<1,
 \qquad q_t=1\quad\text{otherwise}.
\]
The compensated-integral construction of \cite{16}, Section~3,
then gives the optional local martingale
\[
 N=\beta\cdot W^c+(\rho-q)*(\mu-\nu)
                    +(\rho^g-1)\star(\eta-\lambda).
\]
At a right atom the factor $1+\Delta N$ equals $\rho(t,x)$ when
a mark $x$ is realized, and $q_t$ when no jump occurs. For
$a_t=1$, only the first outcome is possible. The left-jump
factor is $\rho^g(t,x)$, with no change at the left-atom graphs.
Every factor is strictly positive.

We check that its exponential is a true density. The
right-jump contribution to the compensator of the squared jumps
of $N$ is
\[
 (\rho-1)^2*\nu+
       \sum_{s\le\cdot,\,0<a_s<1}(1-a_s)(q_s-1)^2,
\]
and the left-jump contribution is $(\rho^g-1)^2\star\lambda^c$.
Cauchy--Schwarz gives, at a right atom,
\[
 (1-a)(q-1)^2
   \le\frac{a}{1-a}\int(\rho-1)^2\nu(\{t\},dx).
\]
For $0<y\le k_3$, we also have
$(y-1)^2\le(1+\sqrt{k_3})^2(\sqrt y-1)^2$.
Combine these bounds with $\operatorname{tr}c\le1$ and
$\int I_{\{A_t\le n\}}\,dA_t\le n$. The total compensated
quadratic variation of $N$ is then bounded by a deterministic
constant, so $N$ is square integrable. The inequality
$(1+v)\log(1+v)-v\le v^2$, for $v>-1$, also bounds the
compensated cost in Gasparyan's criterion \cite{20},
Theorem~1(a). It follows that $Z=\mathcal E(N)$ is uniformly
integrable and $E_{Q_0}Z_\infty=1$.

Its terminal value is strictly positive. Indeed, $N$ converges, its
quadratic variation is finite, and every jump factor is positive. After
the finitely many jumps with absolute size greater than $1/2$,
the logarithmic corrections form an absolutely summable series.
Thus $Z_\infty>0$ defines an equivalent probability $\widetilde Q$
on $\F$ by $d\widetilde Q/dQ_0=Z_\infty$. By \cite{19},
Theorems~3.3--3.4, its parameters are the selected ones.
The martingale constraint puts $\widetilde Q$ in $\Q$, while the
strict violation of the drift inequality for $Y$ contradicts the local-supermartingale
assumption on $Y$.

We treat the left atoms on their countably many disjoint
stopping-time graphs. At such a time $T$, the conditional law
of $\Delta^+W_T$ given $\F_T$ is
$\lambda(\{T\},dx)+(1-a_T^g)\delta_0(dx)$.
If a violating positive likelihood exists, Lemma~\ref{lem:likelihoods} and
measurable selection give one continuous and bounded in the
mark. Restrict it to an $\F_T$-event on which its bound and
conditional first moment are bounded, and set it to $1$
elsewhere. When $a_T^g<1$, the no-jump likelihood is
$(1-\widehat \rho_T^g)/(1-a_T^g)$; when $a_T^g=1$, the
normalization is $\widehat \rho_T^g=1$.

Let $z$ denote this full likelihood, including the no-jump
outcome, so $E[z\mid\F_T]=1$. Its density process is $1$
up to and including $T$, and $z$ afterwards. This is an
optional uniformly integrable martingale defining an equivalent
law. The change affects only the conditional left jump at $T$.
The martingale constraint preserves the local-martingale property of
$X$, whereas a positive conditional mean of $\Delta^+Y_T$
violates the supermartingale property. This proves the assertion
at left atoms.\sourceqed

\subsection{Attainment and measurable selection}\label{sec:attainment}
The local inequality bounds the constrained value. The next
step supplies minimizing multipliers and selects them measurably,
so they can serve as stochastic integrands.

\begin{lemma}[Predictable and optional minimizing multipliers]\label{lem:attainment}
There are a predictable $\R^d$-valued process $\lambda^*$ and
a predictable set $\Gamma$ with $(Q_0\otimes A)(\bar\Gamma)=0$
such that, for $(\omega,t)\in\Gamma$,
\begin{equation}\label{eq:3.17}
 \begin{aligned}
 &\sum_{j=1}^{d+1}c_t^{d+1,j}(\omega)\beta^j
       +\int x^{d+1}(\rho(x)-1)K(\omega,t,dx)\\
 &\quad+\int x^{d+1}(\rho^g(x)-1)K^g(\omega,t,dx)\\
 &\quad+\sum_{i=1}^d\lambda^{*i}
   \left(\sum_{j=1}^{d+1}c_t^{ij}(\omega)\beta^j
           +\int x^i(\rho(x)-1)K(\omega,t,dx)\right.\\
 &\hspace{12em}\left.+\int x^i(\rho^g(x)-1)K^g(\omega,t,dx)\right)
          \le u_t(\omega)
 \end{aligned}
\end{equation}
for every $(\beta,\rho,\rho^g)\in G$, with $G$ as defined in
Section~\ref{sec:optimization}. There is also an optional multiplier
$\kappa^*$ satisfying $x^{d+1}+\kappa^*\pi(x)\le0$
$\lambda^a$-a.e.; it may be chosen equal to $\lambda^*$
outside the left-atom graphs.
\end{lemma}

\sourceproof Fix a point $(\omega,t)$ with
$\LL_{\omega,t}\ne\varnothing$. For the problem in
Section~\ref{sec:optimization}, Lemma~\ref{lem:local-inequalities} gives $J^*\le u_t$.
We apply the separation argument of Lemma~\ref{lem:duality} to prove
\eqref{eq:local-duality} and attainment.
Remove redundant components of $l$, so that the remaining
constraints are linearly independent. Consider the nonempty
convex set
\[
 \Xi:=\{(y_1,y_2):y_1<J(z),\ y_2=l(z)
                     \text{ for some }z\in G\}\subset\R^{d+1}.
\]
Separation gives a nonzero
$\Lambda=(\lambda_1,\lambda_2)\in\R^{d+1}$ for which
\begin{equation}\label{eq:3.21}
 \lambda_1y_1+\lambda_2y_2\le\lambda_1J^*
\end{equation}
on the closure of $\Xi$. Its first coefficient is nonnegative.
To normalize it to one, we must show that it is positive.
Suppose instead that $\lambda_1=0$. Then
$\lambda_2l(z)\le0$ for all $z\in G$. Setting $\beta=0$
and varying the positive $\rho,\rho^g$ within the stated domain gives
\begin{equation}\label{eq:3.22}
 \sum_{i=1}^d\lambda_2^i\left(\int x^i(\rho(x)-1)K(\omega,t,dx)
            +\int x^i(\rho^g(x)-1)K^g(\omega,t,dx)\right)\le0.
\end{equation}

First take $(\omega,t)\in\{a=0\}$. For a continuous $h$
with compact support in an annulus away from zero, both
$\rho=1+\varepsilon h$ and $\rho=1-\varepsilon h$ are admissible
for small $\varepsilon>0$, with $\rho^g=1$. Substituting both
signs into \eqref{eq:3.22} and using a countable determining
class on increasing annuli yields
\begin{equation}\label{eq:3.23}
 \sum_{i=1}^d\lambda_2^ix^i=0\qquad
        K(\omega,t,\cdot)\text{ -- a.e. and }K^g(\omega,t,\cdot)\text{ -- a.e.}
\end{equation}
The assertion for $K^g$ follows by varying $\rho^g$ while keeping
$\rho=1$. Free variation of $\beta$ also makes the covariance
coefficient vanish. Consequently $\lambda_2l(z)=0$ for every
$z\in G$, contrary to the independence of the constraints.

At a right atom, where $0<a<1$ or $a=1$, the normalization
must be retained. Here $K^g=0$ and $K(\omega,t,\cdot)$ is
finite. The atom identities \eqref{eq:3.4} reduce
\eqref{eq:3.22} to
\begin{equation}\label{eq:3.24}
 \sum_{i=1}^d\lambda_2^i\int x^i\rho(x)K(\omega,t,dx)\le0.
\end{equation}
The argument of Lemma~\ref{lem:duality} now implies
$\sum\lambda_2^ix^i=0$ $K(\omega,t,\cdot)$-a.e. This again
forces $\lambda_2l(z)=0$ for all $z\in G$, a contradiction.
The separating coefficient is therefore positive, and
normalizing it gives the required multiplier and duality identity.

Feasibility holds at every relevant point because
$(0,1,1)\in\LL_{\omega,t}$. To obtain a predictable process,
repeat the selection argument of Lemma~\ref{lem:conditional} on the completed,
localized measure $Q_0\otimes A$, using the Polish space
$\R^{d+1}\times\CR^2$. Exhaust $G$ by measurable sets on
which $|J|$ and $|l|$ are bounded. By \cite{3}, IV.33, the
supremum of $J+\lambda l$ over each such set is measurable
in $(\omega,t)$. When the set is nonempty, that supremum is
a finite continuous convex function of $\lambda$. The
countable supremum is therefore jointly measurable and lower
semicontinuous in $\lambda$. The constrained value $J^*$ is
measurable on the completed base by projecting
$\{z\in G:l(z)=0,\ J(z)>a\}$ for each real $a$, just as in
Lemma~\ref{lem:conditional}. Thus the graph
\[
 \left\{(\omega,t,\lambda):
       \sup_{z\in G}\{J(z)+\lambda l(z)\}=J^*(\omega,t)\right\}
\]
is measurable with nonempty closed sections. Select
$\lambda^*$ from this graph and then choose a version on the
original predictable sigma-field. This selects a minimizing
multiplier, not merely a multiplier satisfying the upper bound
$u_t$. The auxiliary measure is sigma-finite: the sets
$\{t\le n,A_t\le n\}$ cover it and have $Q_0\otimes A$-measure
at most $n$.

For the optional multiplier, apply Lemma~\ref{lem:conditional} to the full
conditional left-jump law given $\F_t$. Select $\kappa^*$
on each of the countably many disjoint left-atom graphs, and
put $\kappa^*=\lambda^*$ off those graphs. This gives the
stated optional process.\sourceqed

\section{Construction of the increasing remainder}\label{sec:remainder}
We now use the multipliers to construct the decomposition.
We first write the calculation for $d=1$, then give its vector
form and identify the increasing remainder.

\subsection{The scalar calculation and stochastic integrability}
Lemma~\ref{lem:attainment} gives
a predictable scalar $\lambda^*$ with
\[
 \begin{aligned}
 c_t^{21}\beta^1+c_t^{22}\beta^2
  +\lambda_t^*(c_t^{11}\beta^1+c_t^{12}\beta^2)
  +\int\bigl[x^2(\rho-1)+\lambda_t^*x^1(\rho(x)-1)\bigr]K(t,dx)\\
 {}+\int\bigl[x^2(\rho^g-1)+\lambda_t^*x^1(\rho^g(x)-1)\bigr]K^g(t,dx)\le u_t,
 \end{aligned}
\]
Collecting the coefficients gives
\[
 \begin{aligned}
 &(c_t^{21}+\lambda_t^*c_t^{11})\beta^1
       +(c_t^{22}+\lambda_t^*c_t^{12})\beta^2\\
 &\qquad+\int\bigl[(x^2+\lambda_t^*x^1)\rho(x)
                              -(x^2+\lambda_t^*x^1)\bigr]K(t,dx)\\
 &\qquad+\int\bigl[(x^2+\lambda_t^*x^1)\rho^g(x)
                              -(x^2+\lambda_t^*x^1)\bigr]K^g(t,dx)\le u_t
 \end{aligned}
\]
The variables $\beta^1,\beta^2$ are unrestricted. The functions
$\rho,\rho^g$ retain positivity, integrability, and the appropriate
atom normalization. On the continuous part of the clock, use
$\rho=1+nh$ with continuous nonnegative $h$ of compact annular
support. Letting $n$ increase determines the sign of the
right-jump residual. Varying $\rho^g$ does the same for the
left-jump residual.

For their integral bound, take
$\rho=\rho^g=1-(1-\varepsilon)h_n$, where $0\le h_n\uparrow1$
on nonzero marks and each $h_n$ is continuous with compact
annular support. Apply monotone convergence, then let
$\varepsilon\downarrow0$. At atoms, use normalized
conditional likelihoods and \eqref{eq:3.4}. Together with
free variation of $\beta$, these choices give
\begin{equation}\label{eq:3.25}
 c_t^{21}+\lambda_t^*c_t^{11}=0,\qquad
 c_t^{22}+\lambda_t^*c_t^{12}=0,
\end{equation}
\begin{equation}\label{eq:3.26}
 \begin{gathered}
 x^2+\lambda_t^*x^1\le0\quad(\nu\text{-a.e.}),\qquad
 x^2+\kappa_t^*x^1\le0\quad(\lambda\text{-a.e.}),\\
 -\int(x^2+\lambda_t^*x^1)K(t,dx)
 -\int(x^2+\kappa_t^*x^1)K^g(t,dx)\le u_t.
 \end{gathered}
\end{equation}
Set $f=-\lambda^*$ and $g=-\kappa^*$. The
covariance identities \eqref{eq:3.25} imply
$f^2c^{11}=c^{22}$, which establishes the existence of
$f\cdot X^c$. They also give
\[
 \langle Y^c-f\cdot X^c\rangle
       =(c^{22}-2f c^{12}+f^2c^{11})\cdot A=0.
\]
The continuous residual is therefore zero: no orthogonal
continuous local martingale is left in the decomposition.

For the two jump integrals, write $r=f x^1-x^2$ and
$s=g x^1-x^2$. On the continuous part of $A$,
\eqref{eq:3.26} bounds the density of $r*\nu+s\star\lambda$
by that of $U$. At every right atom, \eqref{eq:3.4} gives
$\int r(t,x)\nu(\{t\},dx)=\Delta U_t$; at every left atom it
gives $\int s(t,x)\lambda(\{t\},dx)=\Delta^+U_t$.
Consequently $d(r*\nu+s\star\lambda)\le dU$ as measures,
with $(0,t]$ and $[0,t)$ for the respective jump directions.
In particular the inequality holds for increments on every
time interval, not just for cumulative values from zero.
By compensation, $r*(\mu-\nu)$ and
$s\star(\eta-\lambda)$ are local martingales of locally
integrable variation. Add them to the compensated jump
martingales of $Y$ already present in \eqref{eq:3.3}. The resulting
jumps are $f\Delta X$ and $g\Delta^+X$;
\eqref{eq:3.4} cancels the compensator terms at atoms.
Galchouk's Theorems~2.1--2.3 in \cite{16} identify these
martingales as the required stochastic integrals. Under the
reference law $Q_0$ we consequently have
\begin{equation}\label{eq:3.27}
 \begin{aligned}
 Y={}&Y_0+(-\lambda^*,-\kappa^*)\circ X
                 +(x^2+\lambda^*x^1)*(\mu-\nu)\\
    &+(x^2+\kappa^*x^1)\star(\eta-\lambda)-U.
 \end{aligned}
\end{equation}
The preceding measure inequality shows that
$[U-r*\nu-s\star\lambda]+r*\mu+s\star\eta$ is increasing.
Thus \eqref{eq:3.27} yields the scalar optional decomposition;
the compensated residuals are not themselves asserted to be
increasing.

\subsection{Vector integrands}
For arbitrary $d\ge1$, use the vector multiplier
$\lambda^*\in\R^d$ from Lemma~\ref{lem:attainment}. Expanding
\eqref{eq:3.17} gives
\[
 \begin{aligned}
 &\sum_{j=1}^{d+1}\left(c_t^{d+1,j}
                   +\sum_{i=1}^d\lambda_t^{*i}c_t^{ij}\right)\beta^j\\
 &\quad+\int\left[\left(x^{d+1}+\sum_{i=1}^d\lambda_t^{*i}x^i\right)\rho(x)
                -\left(x^{d+1}+\sum_{i=1}^d\lambda_t^{*i}x^i\right)\right]
                                                   K(t,dx)\\
 &\quad+\int\left[\left(x^{d+1}+\sum_{i=1}^d\lambda_t^{*i}x^i\right)\rho^g(x)
                -\left(x^{d+1}+\sum_{i=1}^d\lambda_t^{*i}x^i\right)\right]
                                                   K^g(t,dx)\le u_t.
 \end{aligned}
\]
The same choices of $\beta,\rho,\rho^g$ give the covariance and
jump-residual relations
\begin{equation}\label{eq:3.28}
 c_t^{d+1,j}+\sum_{i=1}^d\lambda_t^{*i}c_t^{ij}=0,\qquad j\le d+1,
\end{equation}
\begin{equation}\label{eq:3.29}
 \begin{gathered}
 x^{d+1}+\lambda_t^*\pi(x)\le0\quad(\nu\text{-a.e.}),\qquad
 x^{d+1}+\kappa_t^*\pi(x)\le0\quad(\lambda\text{-a.e.}),\\
 -\int(x^{d+1}+\lambda_t^*\pi(x))K(t,dx)
 -\int(x^{d+1}+\kappa_t^*\pi(x))K^g(t,dx)\le u_t.
 \end{gathered}
\end{equation}
Take $f=-\lambda^*$. If $c^{XX}$ denotes the upper
$d\times d$ block of $c$, \eqref{eq:3.28} implies
$f c^{XX}f'=c^{d+1,d+1}$. This establishes
continuous integrability. The zero-quadratic-variation argument
then gives $Y^c=f\cdot X^c$. Thus $f$ is also the
continuous Galchouk--Kunita--Watanabe integrand, and
\begin{equation}\label{eq:3.30}
 c^{d+1,j}-\sum_{i=1}^d f^ic^{ij}=0,\qquad j\le d+1;
\end{equation}
the two jump integrals follow by applying the scalar construction
to the contractions $f\pi(x)$ and $g\pi(x)$. This identifies both
integrals and yields
\begin{equation}\label{eq:3.31}
 \begin{aligned}
 Y={}&Y_0+(-\lambda^*,-\kappa^*)\circ X
              +(x^{d+1}+\lambda^*\pi(x))*(\mu-\nu)\\
     &+(x^{d+1}+\kappa^*\pi(x))\star(\eta-\lambda)-U
 \end{aligned}
\end{equation}
with $f=-\lambda^*$ and $g=-\kappa^*$.

\subsection{The optional increasing process \texorpdfstring{$C$}{C}}\label{sec:increasing-C}
It remains to identify the increasing process explicitly. Put
$r=f\pi(x)-x^{d+1}$ and
$s=g\pi(x)-x^{d+1}$. Rearranging \eqref{eq:3.31} gives
\[
 C=\bigl[U-r*\nu-s\star\lambda\bigr]+r*\mu+s\star\eta.
\]
The two residuals are nonnegative. Equations~\eqref{eq:3.29}
and \eqref{eq:3.4} show that the bracketed term is increasing.
The remaining terms are increasing optional processes. After
localizing the increasing compensator $U$, compensation gives
finite expectation for the corresponding residual jump sums.
Thus all three terms are finite on finite horizons, and $C$
is optional and increasing, with $C_0=0$. The interval $[0,t)$
allows a left jump immediately after time zero without changing
this initial condition. The continuous integral has been established by
\eqref{eq:3.28}, and the jump integrals by the compensated
residual construction. This completes the representation under
the reference measure $Q_0$.

\section{Uniformity of the decomposition}\label{sec:uniformity}
The multipliers were selected once from the local likelihood
classes in Lemma~\ref{lem:local-inequalities}. Those classes incorporate the supermartingale
assumption for the entire family $\Q$ before the selection is
made. We therefore keep this single pair $f,g$ when changing
the probability law.

Appendix~\ref{app:invariance} proves that the selected pair is
integrable under every equivalent probability and that its
stochastic integral has the same value there. It first uses
Gasparyan's actual-covariation formula to establish integrability,
then compares bounded truncations and passes to the limit.
The argument also establishes independence of the Galchouk
decomposition, since $f$ and $g$ differ only on the optional
thin set of left-atom graphs. Thus the optimization supplies
the integrands, and the invariance argument makes their integral
common to all the equivalent probabilities.

Consequently
\[
 C=Y_0+(f,g)\circ X-Y
\]
is the same process under each law. Section~\ref{sec:increasing-C}
proved that it is optional and increasing under $Q_0$.
The filtration and the chosen versions are fixed,
and equivalence preserves the single null set outside which
the representation and monotonicity hold. The same $f,g,C$
therefore give the decomposition under every $Q\in\Q$ and
under the original probability $P$. No common
localizing sequence for the family of laws is required.

Uniformity asserts the existence of this common choice. It
does not require uniqueness of the multipliers or agreement
between separate minimizing selections. This completes the
proof of Theorem~\ref{thm:1}.\sourceqed

\section{Examples and regression}\label{sec:applications}
We compute the decomposition for one and then two information
releases. In these examples the processes, the Lagrangian, and
the increasing remainder are explicit. We then identify a
linear regression coefficient that is the same for every
sampling law in the specified family.

\subsection{A single information release}
Let $\Omega=\{-1,0,1\}$, let $\xi(\omega)=\omega$, and give
each outcome probability $1/3$ under $P$. Take the full sigma-field
on $\Omega$ and the filtration
\begin{equation}\label{eq:4.1}
 \F_t=\begin{cases}
  \{\varnothing,\Omega\},&0\le t\le1,\\
  \sigma(\xi),&t>1.
 \end{cases}
\end{equation}
Thus the observation is available immediately after time $1$,
but is not included in the information at time $1$. In particular,
$\F_1\ne\F_{1+}$. Define a predictor update $X$ and a cumulative
response $Y$ by
\begin{equation}\label{eq:4.2}
 X_t=\xi\,1_{\{t>1\}},\qquad
 Y_t=(2\xi-|\xi|)\,1_{\{t>1\}}.
\end{equation}
Both processes are bounded, adapted and left-continuous, with
finite variation. They are therefore optional semimartingales.
Their only jumps are left jumps, in our convention:
$\Delta^+X_1=\xi$ and $\Delta^+Y_1=2\xi-|\xi|$.

\begin{samepage}
\noindent The three possible observations are
\begin{center}
\begin{tabular}{c|rrr}
$X_{1+}$ & $-1$ & $0$ & $1$\\
$Y_{1+}$ & $-3$ & $0$ & $1$\\
$2X_{1+}-Y_{1+}$ & $1$ & $0$ & $1$
\end{tabular}
\end{center}
\end{samepage}

The entire class $\Q$ of equivalent martingale laws for $X$
is given by
\begin{equation}\label{eq:4.3}
 Q(\xi=-1)=Q(\xi=1)=p,\qquad
 Q(\xi=0)=1-2p,\qquad 0<p<\tfrac12.
\end{equation}
Indeed, the martingale constraint is simply $E_Q\xi=0$.
For every such law, $E_Q(2\xi-|\xi|)=-2p\le0$.
Before the release the information is trivial; afterwards the
processes are constant. These conditional inequalities also give
the strong supermartingale property of $Y$ at stopping times.
All processes are bounded, so no localization is needed.

Fix $T>1$. To write the Lagrangian, let $q_-,q_0,q_+$ be
arbitrary strictly positive probabilities summing to one, and
remove the constraint $q_-=q_+$. With $b$ denoting the negative
of the multiplier used in Lemma~\ref{lem:duality}, the Lagrangian is
\begin{equation}\label{eq:4.4}
 L(b,q)=E_q[Y_T-bX_T]
       =q_-(b-3)+q_+(1-b).
\end{equation}
Its supremum over these unconstrained probabilities is the
largest of the three possible residuals. Consequently,
\begin{equation}\label{eq:4.5}
 \inf_{b\in\R}\sup_q L(b,q)
 =\inf_{b\in\R}\max\{b-3,0,1-b\}
 =0=\sup_{Q\in\Q}E_QY_T.
\end{equation}
Every $b\in[1,3]$ attains the infimum. The final supremum is
approached as $p\downarrow0$; it is not attained by an equivalent
law. Multiplier attainment does not require that supremum to be
attained.

For every minimizing $b$, the three values of $bX_T-Y_T$ are
$3-b,0,b-1$, all nonnegative. Thus
\begin{equation}\label{eq:4.6}
 C_t=\bigl((b-2)\xi+|\xi|\bigr)1_{\{t>1\}},\qquad
 Y=(b,b)\circ X-C.
\end{equation}
Here the constant pair means $f=g=b$; only the
left-jump integral contributes. The process $C$ is zero until
the release, makes one nonnegative left jump, and then stays
constant. It is optional and increasing. For the particular
choice $b=2$,
\begin{equation}\label{eq:4.7}
 Y=2X-C,\qquad C_t=|\xi|1_{\{t>1\}}=|X_t|.
\end{equation}
These identities hold on every path. Neither the coefficient
nor $C$ depends on $p$, which makes uniformity under all
$Q\in\Q$ and under $P$ explicit.

\subsection{Both jump directions}
For an example with both integrands, let $\xi$ and $\zeta$ be
independent and uniform on $\{-1,0,1\}$ under $P$. The
filtration is trivial for $t<1$, equals $\sigma(\xi)$ for
$1\le t\le2$, and equals $\sigma(\xi,\zeta)$ for $t>2$.
Set
\begin{equation}\label{eq:4.8}
 \begin{aligned}
 X_t&=\xi1_{\{t\ge1\}}+\zeta1_{\{t>2\}},\\
 Y_t&=(2\xi-|\xi|)1_{\{t\ge1\}}
       +(2\zeta-|\zeta|)1_{\{t>2\}}.
 \end{aligned}
\end{equation}
The first observation gives the right jump $\Delta X_1=\xi$;
the second gives the left jump $\Delta^+X_2=\zeta$.
The class $\Q$ consists exactly of the equivalent laws satisfying
\[
 E_Q\xi=0,\qquad E_Q[\zeta\mid\xi]=0.
\]
Independence under $Q$ is not required. Under each of these laws,
the conditional means of the response increments are
$-E_Q|\xi|$ and $-E_Q[|\zeta|\mid\xi]$, respectively.
The hypotheses of Theorem~\ref{thm:1} therefore hold. Its
representation is explicit:
\begin{equation}\label{eq:4.9}
 f=g=2,\qquad Y=(2,2)\circ X-C,\qquad
 C_t=|\xi|1_{\{t\ge1\}}+|\zeta|1_{\{t>2\}}.
\end{equation}
Now $C$ accumulates the magnitudes of the two updates. It need
not equal $|X|$: opposite predictor updates can cancel while
$C$ continues to increase. This also illustrates the distinction
between a nonnegative residual and an increasing residual.
The two jump directions here express a specified information
convention: one observation is included at its release time and
the other only immediately afterwards.

\subsection{A regression coefficient common to several laws}\label{sec:regression}
For the single-release example, fix $T>1$. The predictor is
$X_T=\xi$ and the response is $Y_T=2\xi-|\xi|$. Here $\xi$
is the random observation, while $b$ is the coefficient to be
fitted. Once $X_T$ is observed, $bX_T$ is the fitted response.
We consider linear regression through the origin, with
squared-error loss.

The different probability measures describe possible sampling
distributions for this same predictor--response pair. Under
\eqref{eq:4.3}, changing $p$ changes how often a nonzero
update occurs, while positive and negative updates remain
equally likely. For example, the probability of a zero update
is $0.8$ when $p=0.1$ and $0.2$ when $p=0.4$. The possible
observations are the same in both cases. Equivalence requires
all three outcomes to retain positive probability; the
martingale constraint requires the two nonzero outcomes to
have equal probabilities.

The regression calculation is explicit. For any real $b$ and
every $Q\in\Q$,
\begin{equation}\label{eq:4.10}
 E_Q[(bX_T-Y_T)^2]
 =p(3-b)^2+p(b-1)^2
 =2p\bigl((b-2)^2+1\bigr).
\end{equation}
Since $p>0$, the unique minimizing coefficient is $b=2$
under every law in the family. In particular, this includes
the original law $P$, for which $p=1/3$. Thus the same
population regression coefficient works when the frequency
of updates changes within this family, although the minimum
expected loss $2p$ changes with the law.

The coefficient $2$ also belongs to the interval $[1,3]$
obtained from the Lagrangian. It therefore gives the upper fit
$2X_T\ge Y_T$ and the representation \eqref{eq:4.7} with
$C_t=|\xi|1_{\{t>1\}}$. Both the fitted coefficient and the
formula for $C$ are common to the laws. The distribution of
$C$ still depends on $p$. The common least-squares optimum
here follows from the symmetry of the specified sampling laws.
If a free intercept is also fitted, its optimal value is
$-2p$, while the slope remains $2$; the intercept is therefore
law dependent.

To distinguish a population coefficient from its estimation,
let $w_-,w_0,w_+$ be nonnegative weights summing to one,
with $w_-+w_+>0$. These can be probabilities of another
sampling law or frequencies in a separate training sample,
fixed before the observation being fitted. With the same
three possible outcomes and the upper-fit constraint, the
weighted regression is
\begin{equation}\label{eq:4.11}
 \min_{1\le b\le3}
 \{w_-(3-b)^2+w_+(b-1)^2\},\qquad
 b^*=\frac{3w_-+w_+}{w_-+w_+}\in[1,3].
\end{equation}
For the population laws in $\Q$, $w_-=w_+=p$ and $b^*=2$.
Sample frequencies need not be balanced, even when the
sampling law belongs to $\Q$, so a sample estimate need not
equal $2$ exactly. More generally, weights
$(w_-,w_0,w_+)=(0.6,0.2,0.2)$ give $b^*=2.5$; this
sampling law is equivalent to $P$ but lies outside $\Q$.
Every coefficient in $[1,3]$ still gives the common pathwise
upper fit. Thus invariance of a representation and invariance
of a loss-minimizing coefficient are separate properties.

The two-release example has the same conditional interpretation.
Fit each response increment by its corresponding predictor
increment, using the sum of the two squared errors.
Under every $Q\in\Q$, the first observation has a centered
law on $\{-1,0,1\}$. Given $\xi$, the second observation
also has a centered law on this set, because
$E_Q[\zeta\mid\xi]=0$. The conditional probabilities of
$\zeta=-1$ and $\zeta=1$ are therefore equal and strictly
positive. Applying \eqref{eq:4.10} first unconditionally and
then conditionally on $\xi$ gives coefficient $2$ at each
release, under every $Q$. This supplies the predictable and
optional integrands $f=g=2$ in \eqref{eq:4.9}.

For general optional processes, the theorem supplies one
representation with an increasing correction under all the
specified laws. Interpreting the integral as an upper fit
requires the predictor and response processes to satisfy the
theorem's assumptions. A statistical loss can then select
among feasible representations. Existence of an optimizer,
estimation from data, and a common optimizer across laws
require additional arguments; the finite calculation above
establishes the last property for this particular family.

\appendix
\section{Localization and invariance of the integral}\label{app:details}
This appendix supplies the two arguments needed to pass from the
local construction to the representation in Theorem~\ref{thm:1}.
All stopping and projection statements are on the original
filtration; completing an auxiliary measure for selection does
not augment that filtration.

\subsection{Localization of a signed strong supermartingale}
\label{app:localization}
Work under the fixed martingale probability $Q_0$ from
Section~\ref{sec:local-data}; all expectations in this subsection
are under $Q_0$. Start with a closed strong-supermartingale
piece of the localization. Let $\xi$ be an integrable closing
variable from below and subtract the optional martingale
$E[\xi\mid\F_t]$. The resulting process $V$ is nonnegative,
by the optional section theorem. On a bounded time interval a
strong supermartingale has such a closing variable: use its
terminal value and extend the process constantly afterwards.
Thus the reduction imposes no nonnegativity assumption on $Y$.
We use the ordinary and broad stopping conventions of
\cite{15}, Section~1; a broad stopping time is a stopping time
for $(\F_{t+})$.

Let $R_n=n\wedge\inf\{t\ge0:V_t>n\}$, with the infimum of the
empty set equal to infinity. This is a broad stopping time.
Regular paths are bounded on compact time intervals, so
$R_n\uparrow\infty$ almost surely. Split the exit into
$T_n=R_n$ on $\{R_n<\infty,V_{R_n}>n\}$ and $T_n=\infty$
elsewhere, and let $S_n=R_n$ on the remaining finite-exit
event, with $S_n=\infty$ elsewhere. The graph of $T_n$ is
$\{V>n\}\cap[0,R_n]$, an optional set with at most one point
in each time section. Hence $T_n$ has an ordinary stopping-time
version. The remaining time $S_n$ is broad. These assertions
use the section theorem without the usual conditions
\cite{18,21}.

Define $V^{(n)}$ to follow $V$ through time $R_n$. After that
time it is constant at $V_{T_n}$ on the ordinary-exit event,
and at $V_{S_n+}$ on the other event. Optional sampling for
$V$ and for the nonnegative $(\F_{t+})$-supermartingale $V_+$
gives integrability of the two exit values; see \cite{21},
Appendix~I, no.~5(c). Moreover,
\[
 0\le V^{(n)}_t\le
 n+V_{T_n}1_{\{T_n<\infty\}}
       +V_{S_n+}1_{\{S_n<\infty\}},\qquad t\ge0.
\]
The right side is integrable. The process $V^{(n)}$ is the
pointwise limit of $V$ stopped at the ordinary times
$T_n\wedge(S_n+1/k)$. Conditional Fatou proves its strong
supermartingale property, and the displayed domination gives
class $(D)$, including evaluation at broad stopping times.
At $S_n$ the limit retains $V_{S_n}$; only immediately after
$S_n$ does it take $V_{S_n+}$. Thus no broad stop has been
treated as an ordinary stop.

Galchouk's Theorem~3.6 in \cite{15} gives
$V^{(n)}=M^{(n)}-U^{(n)}$, with $M^{(n)}$ a closed optional
martingale and $U^{(n)}$ strongly predictable, increasing and
integrable, starting at zero. Applying the same exit operation
to a later piece gives a decomposition of $V^{(n)}$: uniform
integrability of its closed martingale justifies passage from
ordinary stops to the broad-stop limit.
Strong predictability is preserved: ordinary stopping retains
right jumps through $T_n$ and left jumps strictly before $T_n$;
broad stopping as used here retains both through $S_n$.
The corresponding indicator for right jumps is predictable,
and that for left jumps is optional. Uniqueness in
\cite{15}, Theorem~3.5, or \cite{16}, Lemma~4.2, therefore
makes the decompositions agree on their common intervals.
They define processes $M,U$ with $V=M-U$ and $U$ increasing.

For completeness, the right-limit requirement in Galchouk's
localization must also be checked. On every class-$(D)$ piece,
strong predictability and the martingale sampling identity give
\[
 \Delta^+U^{(n)}_t
   =V^{(n)}_t-E[V^{(n)}_{t+}\mid\F_t]
   \le V^{(n)}_t.
\]
First obtain this at ordinary stopping times and then use the
optional section theorem. By consistency and $R_n\uparrow\infty$,
it gives $0\le\Delta^+U\le V$ for the joined processes.
In particular, $U_{R_n}\le U^{(n)}_\infty$, and
\[
 U_{R_n+}1_{\{R_n<\infty\}}
 \le U^{(n)}_\infty
           +V_{T_n}1_{\{T_n<\infty\}}.
\]
In the broad-exit case the left jump at the boundary is already
included in $U^{(n)}$; in the ordinary-exit case it is bounded
by $V_{T_n}$. Also $V_{R_n+}1_{\{R_n<\infty\}}$ is
integrable, using $E[V_{T_n+}\mid\F_{T_n}]\le V_{T_n}$
and the bound for $V_{S_n+}$. Hence $M_{R_n+}$ has the
required integrability at each finite boundary. Since $M$
agrees with the closed $M^{(n)}$ on $[0,R_n]$, it is an
optional local martingale in the sense of \cite{15},
Definition~1.4. The bounds also give local integrability of $U$.
Add back the closing martingale and join the original local
pieces, again by uniqueness. This proves the signed local
decomposition used in Section~\ref{sec:local-data}.

\subsection{Unbounded integrands and equivalent probabilities}
\label{app:invariance}
Use the fixed reference martingale law $Q_0$ from
Section~\ref{sec:local-data}, and let $\widetilde Q\sim Q_0$
be any equivalent probability. Its closed optional density is
$Z_t=E_{Q_0}[d\widetilde Q/dQ_0\mid\F_t]$. In this paragraph,
$X^r,X^g$ are the reference-law martingale components, and
$R^r=f\cdot X^r$, $R^g=g\star X^g$ are the integrals already
constructed in the proof. All components start at zero;
the initial value $X_0$ is kept separately.

Gasparyan's Theorem~3.3 in \cite{19} gives the
$\widetilde Q$-local martingales $X^r-B^r$ and $X^g-B^g$, where
\[
 B^r=\int_{(0,\cdot]}Z_s^{-1}\,d[X^r,Z^r]_s,
 \qquad
 B^g=\int_{[0,\cdot)}Z_{s+}^{-1}\,d[X^g,Z^g]_{s+}.
\]
These are actual-covariation corrections; the predictable-bracket
formula is the separate Theorem~3.4 of that paper. Applying
Theorem~3.3 also to $R^r,R^g$, and using covariation of
stochastic integrals, gives the transformed integrals
\[
 R^r-f\cdot B^r,\qquad R^g-g\star B^g.
\]
The finite-variation integrals in this display exist. Indeed,
strict positivity of the terminal density implies simultaneous
strict positivity of $Z,Z_-,Z_+$ outside an evanescent set
\cite{21}, Appendix~I, no.~5(e). Their reciprocals are bounded
on each finite compact interval on that set. Cauchy--Schwarz
for continuous covariation and for the two jump sums yields
\[
 \begin{aligned}
 \int_{(0,t]}|f_s\,dB^r_s|
 &\le \sup_{s\le t}Z_s^{-1}
                  [R^r]_t^{1/2}[Z^r]_t^{1/2},\\
 \int_{[0,t)}|g_s\,dB^g_{s+}|
 &\le \sup_{s<t}Z_{s+}^{-1}
                  [R^g]_t^{1/2}[Z^g]_t^{1/2}.
 \end{aligned}
\]
In vector dimension, take the scalar contractions before the
absolute value. Both bounds are finite; there is no assumption
that each coordinate integral exists separately.

The transformed integrals have respectively the jumps
$f\Delta(X^r-B^r)$ and $g\Delta^+(X^g-B^g)$, and the
corresponding continuous covariations. Their local-martingale
square-function criteria, \cite{16}, Theorems~2.1--2.3,
therefore establish integrability of $f,g$ against the
transformed martingale components. Adding back the finite-variation
corrections proves integrability under $\widetilde Q$ and
recovers the same integral $R^r+R^g$. This argument applies to
an arbitrary equivalent probability; it does not assert that
the integral is a local martingale when that probability is not
in $\Q$.

It remains to identify this with the integral defined from
simple integrands. The pair $(f,g)$ agrees off the optional
thin set of left-compensator atom graphs. Thus its bounded
truncations
\[
 f_n=f1_{\{|f|\le n\}},\qquad
 g_n=g1_{\{|g|\le n\}}
\]
belong to the paired sigma-field of K\"uhn--Stroh
\cite{22}, Section~3. Their Theorem~3.5 gives
uniqueness and independence of the decomposition for each
bounded integral. These bounded integrals also agree under
equivalent probabilities: the simple integrals are pathwise,
and convergence in probability on a finite horizon is
preserved by equivalence. For $d>1$ apply this bounded
statement to each coordinate and sum.

Under each probability, dominated convergence for the
already constructed martingale integrals and for the
finite-variation corrections gives uniform convergence in
probability of the bounded integrals to the integral above.
For the martingale terms one can localize their square
functions and use the integral criteria in \cite{16}; the
finite-variation terms use ordinary dominated convergence.
The limit is therefore independent of the probability and
of the decomposition used to construct it. This proves the
claim for the present unbounded pair without applying the
bounded theorem to an unbounded integrand. Taking
$\widetilde Q=P$ gives the result under the original probability.
Since all the laws are equivalent, the pathwise identity and the increase of $C$
hold outside the same null set; no common localizing sequence
for the whole family of laws is required.

\clearpage
\section*{Acknowledgments}

The author acknowledges the use of OpenAI's ChatGPT and Codex for
mathematical discussion, assistance in developing and reviewing proof
arguments and examples, literature and reference checks, and drafting
and revising the exposition and the \LaTeX{} manuscript. The author
is responsible for the statements, arguments, references, and
conclusions of this work.

This work was undertaken by the author as an independent researcher.
The author is employed by Wells Fargo, but this research received no
funding from Wells Fargo. The views and conclusions expressed in this
paper are the author's own and do not represent those of Wells Fargo.

\end{document}